\documentclass[a4paper]{article}
\usepackage[T1]{fontenc}
\usepackage[english]{babel}
\usepackage{mathtools}
\usepackage{amsmath}
\usepackage{amsfonts,amssymb}
\usepackage{amsthm}
\usepackage{esint}

\usepackage{mathrsfs}

\usepackage{graphicx}

\newcommand{\R}{\mathbb{R}}
\newcommand{\N}{\mathbb{N}}

\newcommand{\Z}{\mathbb{Z}}
\newcommand{\Ker}{{\operatorname {Ker}}}

\newcommand{\bx}{\mathbf{x}}

\newcommand{\dx}{\,\mathrm{d}x}

\newcommand{\bw}{\mathbf{w}}
\newcommand{\bW}{\mathbf{W}}
\newcommand{\bV}{\mathbf{V}}

\newcommand{\be}{\mathbf{e}}

\newcommand{\curl}{\operatorname{curl}}

\newcommand{\bv}{\mathbf{v}}
\newcommand{\by}{\mathbf{y}}

\newtheorem{theorem}{Theorem}[section]

\newtheorem*{remark*}{Remark}

\title{Solution of the Nonstationary Stokes System in the Exterior of a Sphere}
\author{A.V.\,Gorshkov}

\begin{document}
\maketitle
\begin{abstract}This paper extends the author's previous work on the Stokes flow past a disc to the three-dimensional case of a sphere. As in the planar case, the no-slip condition is reformulated in terms of the vorticity, and the resulting initial-boundary value problem is solved explicitly by means of Weber-type transforms, including a degenerate one with a nontrivial kernel.
 The kernel of this transform contains the curl of the stationary solution of the Stokes system, to which the nonstationary solution stabilizes in contrast to the planar case, where no such steady state exists (the Stokes paradox).

\textit{Keywords: Stokes system, exterior of the sphere, flow around a sphere.}
\end{abstract}

\section{Introduction}

In the exterior of the ball, $B_{r_0}=\{\bx\in\mathbb R^3:\ |\bx|>r_0\}$, of radius $r_0>0$ we study the nonstationary Stokes system
\begin{align}
&\frac{\partial\bv(t,\bx)}{\partial t}-\Delta\bv+\nabla p=0, \label{st1}\\
&\operatorname{div}\bv=0, \label{st2}\\
&\bv\big|_{|\bx|=r_0}=0, \label{st3}\\
&\bv(t,\bx)\to\bv_\infty, \quad |\bx|\to\infty, \label{st4}\\
&\bv\big|_{t=0}=\bv_0(\bx), \label{st5}
\end{align}
where $(t,\bx) \in \R_+ \times B_{r_0}$, $\bv(t,\bx)$ is the velocity field, $p(t,\bx)$ is the pressure, and $\bv_\infty\in\mathbb R^3$ is a given constant vector of the free stream. The initial velocity distribution is assumed to be compatible with the boundary conditions:
\begin{equation} \label{initboundsol}
\operatorname{div}\bv_0=0,\qquad \bv_0\big|_{|\bx|=r_0}=0,\qquad
\bv_0(\bx)\to\bv_\infty,\ |\bx|\to\infty .
\end{equation}

Despite the extensive literature on stationary and nonstationary exterior Stokes problems, relatively few results are available for the specific case of a spherical domain. An axisymmetric solution was obtained by Rusanov~\cite{Rusanov}. In~\cite{FLRO} a modification of Lamb's solution of the stationary problem for a sphere is presented. In this paper we give a complete and fairly compact solution of the initial-boundary value problem in vorticity form.

The solution formula presented here generalizes to three dimensions the formula obtained by the author in~\cite{G1} for the two-dimensional Stokes problem. The scheme of construction remains the same. Applying the curl operator reduces the Stokes system to the three-dimensional heat equation. Next, an auxiliary div--curl problem with the homogeneous no-slip condition is solved. In the two-dimensional case the no-slip condition is a condition of orthogonality to a countable family of harmonic functions. For the three-dimensional problem in the exterior of a sphere, the author derived in~\cite{G2} an analogous condition of orthogonality to harmonic fields.

In three-dimensional spherical geometry vorticity $\bw(t,\bx) = \curl \bv(t,\bx)$ is expanded in three vector spherical harmonics with coefficients $w_{\ell m}^{r}(t,r)$, $w_{\ell m}^{(1)}(t,r)$, $w_{\ell m}^{(2)}(t,r)$. The first of these harmonics is radial, and the other two are tangential.

For general three-dimensional domains, the no-slip condition implies that the normal component of the vorticity vanishes on the boundary (for the sphere, $w_{\ell m}^{r}(t,r_0) = 0$). That is, the homogeneous Dirichlet condition for the velocity yields an analogous boundary condition for the vorticity. In the case of the sphere, however, there are two such boundary conditions: in terms of spherical harmonics, the two vorticity components $w_{\ell m}^{r}(t,r)$ and $w_{\ell m}^{(1)}(t,r)$ must satisfy different boundary conditions. Only the third vorticity component satisfies the integral condition of orthogonality to harmonic fields.

As in the two-dimensional Stokes system, the integral orthogonality condition transforms into a Robin boundary condition, and the problem becomes a pure boundary value problem. Since all vorticity components satisfy the heat equation and the vorticity is orthogonal to the harmonic fields, Green's formulas yield a boundary condition for the remaining third vorticity component.

An essential feature of the 3D problem is the existence of a stationary solution $\hat \bV(\bx)$ of the Stokes system, the \textit{stokeslet}. The curl of the stokeslet, $\hat \bW(\bx) = \curl \hat \bV(\bx)$, is expressed only through the third spherical harmonic $w_{\ell m}^{(2)}(t,r)$, the first two being zero.

The resulting boundary value problem for the heat equation is solved by Weber transforms. One of them is degenerate, and its one-dimensional kernel contains the stationary solution of the Stokes system. The general solution formula in vorticity form reads
$$
\curl \bv(t,\bx) =  \hat \bW(\bx) + F^{*} \left [ e^{-\lambda^2 t} F [ \curl \bv_0(\bx) ] \right ].
$$
Here $F$ and $F^{*}$ denote the direct and inverse special vector Weber transforms, built on the generalized eigenfunctions of the spherical-harmonic components of the Laplace operator. The inverse transform $F^*$ is defined on functions from $\Ker^\perp F$.

The stationary solution $\hat \bW(\bx) = (\bw_0(\bx),\be_0) \be_0$ is the one-term Fourier expansion of the initial datum $\bw_0(\bx) = \curl \bv_0(\bx)$ with respect to $\Ker F = \{\be_0\}$. It is always nonzero if $\bv_\infty \neq 0$. Therefore $\bw(t,\bx) \to \hat \bW(\bx)$ as $t \to \infty$, in agreement with Heywood's general theory, according to which nonstationary solutions of the Stokes system for flows past obstacles converge to stationary ones (see~\cite{Hw}).

The velocity field of the solution is recovered by the Biot--Savart law:
$$
\bv(t, \bx) = -\frac{1}{4\pi} \iiint_{B_{r_0}} \frac{(\bx-\by)\times \bw(t, \by)}{|\bx-\by|^3} \,d\by + \bv_\infty.
$$

\section{The Stokes system in vorticity form and its stationary solution}
Applying the operator $\curl$ to \eqref{st1}, we obtain the vector heat equation for the vorticity $\bw = \curl \bv$:
\begin{align}
\frac{\partial\bw}{\partial t}-\Delta\bw=0, \quad (t,\bx) \in \R_+ \times B_{r_0}, \label{w1}
\end{align}
supplemented by the solenoidality condition and the initial and boundary conditions:
\begin{align}
&\operatorname{div}\bw=0,   \label{w2}\\
&\bw(t,\bx)\to0, \quad |\bx|\to\infty, \label{w3}\\
&\bw\big|_{t=0}=\bw_0(\bx), \label{w4}
\end{align}
where $\bw_0=\curl\bv_0$. The only condition not reflected in this system is the no-slip condition \eqref{st3}, which will be of integral nature.

We expand $\bw$ in vector spherical harmonics:
\begin{equation} \label{vorticity_repres}
\bw=\sum_{\ell=1}^\infty\sum_{m=-\ell}^{\ell}\Big(w^r_{\ell m}(t,r)\,\mathbf Y_{\ell m}
+w^{(1)}_{\ell m}(t,r)\,\mathbf\Psi_{\ell m}+w^{(2)}_{\ell m}(t,r)\,\mathbf\Phi_{\ell m}\Big),
\end{equation}
where
\begin{align*}
&\mathbf {Y} _{\ell m}=Y_{\ell }^{m}{\hat {\mathbf {r} }},\\
&\mathbf {\Psi } _{\ell m}=r\nabla Y_{\ell }^{m},\\
&\mathbf {\Phi } _{\ell m}=\mathbf {r} \times \nabla Y_{\ell }^{m},
\end{align*}
$Y_{\ell }^{m}$ is the scalar spherical harmonic
$$
Y_{\ell }^{m}(\theta ,\varphi )={\sqrt {{\frac {(2\ell +1)}{4\pi }}{\frac {(\ell -m)!}{(\ell +m)!}}}}\,P_{\ell }^{m}(\cos {\theta })\,e^{im\varphi },
$$
and $P_{\ell }^{m}$ are the associated Legendre polynomials:
$$P_{\ell }^{m}(x)={\frac {(-1)^{m}}{2^{\ell }\ell !}}(1-x^{2})^{m/2}\ {\frac {d^{\ell +m}}{dx^{\ell +m}}}(x^{2}-1)^{\ell },~
-\ell \leq m \leq \ell.
$$

Since $\mathbf\Psi_{00}=\mathbf\Phi_{00}=0$, and the coefficient $w^r_{00}$ of the vorticity equals to zero, the harmonic with $\ell=0$ is absent from the expansion of $\bw$, and $\ell\ge1$.

We denote the radial part of the scalar Laplacian by
\begin{equation*}
\Delta_\ell f=\frac{1}{r^2}\frac{d}{dr}\!\left(r^2\frac{df}{dr}\right)-\frac{\ell(\ell+1)}{r^2}f
= f''+\frac{2}{r}f'-\frac{\ell(\ell+1)}{r^2}f .
\end{equation*}

Then the vector Laplacian takes the form
\begin{equation*}
\begin{aligned}
\nabla^2\mathbf w=\sum_{\ell,m}\Bigg[
&\left(\Delta_\ell w^{r}_{\ell m}-\frac{2}{r^2}w^{r}_{\ell m}
+\frac{2\ell(\ell+1)}{r^2}w^{(1)}_{\ell m}\right)\mathbf Y_{\ell m}\\
+&\left(\Delta_\ell w^{(1)}_{\ell m}+\frac{2}{r^2}w^{r}_{\ell m}\right)\mathbf\Psi_{\ell m}
+\Delta_\ell w^{(2)}_{\ell m}\,\mathbf\Phi_{\ell m}\Bigg].
\end{aligned}
\end{equation*}

Equation \eqref{w1} splits into independent systems for each pair $(\ell,m)$. We obtain the following system for the functions $w^r_{\ell m}$, $w^{(1)}_{\ell m}$, $w^{(2)}_{\ell m}$ of $t>0$, $r>r_0$:
\begin{align}
&\frac{\partial w^r_{\ell m}(t,r)}{\partial t}=\Delta_\ell w^r_{\ell m}-\frac{2}{r^2}\,w^r_{\ell m}+\frac{2\ell(\ell+1)}{r^2}\,w^{(1)}_{\ell m}, \label{h1}\\
&\frac{\partial w^{(1)}_{\ell m}(t,r)}{\partial t}=\Delta_\ell w^{(1)}_{\ell m}+\frac{2}{r^2}\,w^r_{\ell m}, \label{h2}\\
&\frac{\partial w^{(2)}_{\ell m}(t,r)}{\partial t}=\Delta_\ell w^{(2)}_{\ell m}. \label{h3}
\end{align}

In the author's paper~\cite{G2} it is proved that the no-slip condition \eqref{st3} implies that $\bw$ satisfies the orthogonality conditions with respect to the harmonic fields $\{\mathcal H_{\ell m}\}$:
\begin{align} \label{ortcond}
\iiint_{B_{r_0}}\bw(t,\bx) \cdot \overline{\mathcal H_{\ell m}(\bx)}
\dx = (2\ell+1)\, v_{\infty, \ell m}^{r},\quad \ell \in \N,\ m\in\Z \cap [-\ell,\ell],
\end{align}
where $v_{\infty, \ell m}^{r}$ is the radial component of $\bv_\infty$ at the spherical harmonic $\mathbf{Y}_{\ell m}$, and
 $$\mathcal H_{\ell m}(\bx) = \frac {\mathbf{\Phi}_{\ell m} \left ( \bx/|\bx| \right ) } {|\bx| ^{\ell+1}}$$ is a solenoidal field satisfying
$\curl^2 \mathcal H_{\ell m} =0$ and, consequently, harmonic.

The radial components $\{v_{\infty, \ell m}^{r}\}$ are nonzero only for $\ell=1$. That is, the right-hand side of the orthogonality condition \eqref{ortcond} is nonzero only for $\ell=1$, and only if $\bv_\infty \neq 0$. It is precisely this nonzero part of \eqref{ortcond} that produces the wake of the obstacle at infinity. Since
\begin{equation*}
w^{(2)}_{\ell m}(t,r)=\frac{1}{\ell(\ell+1)\,r^2}\int_{|\bx|=r}\bw(\bx)\cdot\overline{\mathbf\Phi_{\ell m}\left(\bx/|\bx|\right)}\,dS(\bx),
\end{equation*}
in terms of the coefficients $w^{(2)}_{\ell m}(t,r)$ the orthogonality condition reads
\begin{align}\label{ortcond1}
\int_{r_0}^\infty s^{1-\ell} w_{\ell m}^{(2)}(s)\,ds = \frac{2\ell+1}{\ell(\ell+1)}\, v_{\infty, \ell m}^{r}.
\end{align}

The solenoidality condition \eqref{w2} in spherical harmonics takes the form
\begin{equation}
\frac{\partial w^r_{\ell m}}{\partial r}+\frac{2}{r}\,w^r_{\ell m}-\frac{\ell(\ell+1)}{r}\,w^{(1)}_{\ell m}=0. \label{h4}
\end{equation}

Then the no-slip condition \eqref{st3} leads to two boundary conditions at $r=r_0$:
\begin{align}
&w^r_{\ell m}(t,r_0)=0, \label{h5}\\
&r_0\,\frac{\partial w^r_{\ell m}}{\partial r}(t,r_0)-\ell(\ell+1)\,w^{(1)}_{\ell m}(t,r_0)=0, \label{h6}
\end{align}
and to the integral condition \eqref{ortcond1}.

System \eqref{h1}--\eqref{h3} is supplemented by conditions at infinity and initial data:
\begin{gather}
w^r_{\ell m},\ w^{(1)}_{\ell m},\ w^{(2)}_{\ell m}\to0,\quad r\to\infty, \label{h8}\\
w^r_{\ell m}(0,r)=w^r_{0,\ell m}(r),\qquad w^{(1)}_{\ell m}(0,r)=w^{(1)}_{0,\ell m}(r),\qquad w^{(2)}_{\ell m}(0,r)=w^{(2)}_{0,\ell m}(r). \label{h9}
\end{gather}

\begin{remark*}
If the compatibility condition \eqref{initboundsol} between the initial velocity $\bv_0$ and the boundary conditions holds, then $\bw_0$ satisfies \eqref{ortcond1}, \eqref{h5}, \eqref{h6}. This compatibility requirement can be slightly relaxed. For instance, the boundary conditions \eqref{h5}, \eqref{h6} may fail for the initial data; this leads to some loss of smoothness of the solution, since the solution itself will satisfy them for $t>0$. The integral condition of orthogonality to harmonic fields \eqref{ortcond1}, however, must hold.
\end{remark*}

By analogy with the two-dimensional problem of flow past a circle (see~\cite{G1}), the integral condition \eqref{ortcond1} reduces to a boundary condition. To this end, multiply \eqref{h3} by $r^{1-\ell}$ and integrate over $(r_0,\infty)$. Then
\begin{equation*}
\frac{d }{dt} \int_{r_0}^\infty w^{(2)}_{\ell m}(t,r)\,r^{1-\ell}\,dr =\int_{r_0}^\infty r^{1-\ell}\,\Delta_\ell w^{(2)}_{\ell m}(t,r)\,dr = 0,
\end{equation*}
and integrating the last equality by parts we obtain the missing third boundary condition:
\begin{equation}
r_0\,\frac{\partial w^{(2)}_{\ell m}}{\partial r}(t,r_0)+(\ell+1)\,w^{(2)}_{\ell m}(t,r_0)=0. \label{h7}
\end{equation}

Thus we have obtained a boundary value problem for the vector heat equation \eqref{w1}.

\vskip 0.5cm
The stationary solution of problem \eqref{st1}--\eqref{st4} has the form
\begin{align*}
&\bv(\bx)=\bv_\infty-\frac{3r_0}{4}\left(\frac{\bv_\infty}{r}+\frac{(\bv_\infty\cdot \bx)\,\bx}{r^3}\right)
-\frac{r_0^3}{4}\left(\frac{\bv_\infty}{r^3}-\frac{3(\bv_\infty\cdot \bx)\,\bx}{r^5}\right), \\
&
p(\bx)=-\frac{3r_0}{2}\,\frac{\bv_\infty\cdot \bx}{r^3}.
\end{align*}

In vector spherical harmonics it is represented as
\begin{equation*}
\bv=\sum_{m=-1}^{1}\Big(V^r_{1m}(r)\,\mathbf Y_{1m}+V^{(1)}_{1m}(r)\,\mathbf\Psi_{1m}\Big),
\end{equation*}
where
\begin{align*}
&V^r_{1m}=v^r_{\infty,1m}\left(1-\frac{3r_0}{2r}+\frac{r_0^3}{2r^3}\right),\\
&V^{(1)}_{1m}=v^r_{\infty,1m}\left(1-\frac{3r_0}{4r}-\frac{r_0^3}{4r^3}\right),\\
&V^{(2)}_{1m}=0,
\end{align*}
and $$\bv_\infty=\sum_{m=-1}^1 v^r_{\infty,1m}(\mathbf Y_{1m}+\mathbf\Psi_{1m}).$$ In the last formula only the harmonics with $\ell=1$ are nonzero.

The curl of this solution is given by
\begin{equation*}
\bw=\curl\bv=\frac{3r_0}{2}\,\frac{\bx\times\bv_\infty}{r^3}.
\end{equation*}

In spherical harmonics, $w^r_{1m}=w^{(1)}_{1m}=0$, and the stationary solution is represented by the last harmonic $w^{(2)}_{1m}$ alone:
$$
w^{(2)}_{1m}=\frac{3}{2}\,\frac{r_0\,v^r_{\infty,1m}}{r^2}.
$$

\section{Solution of the nonstationary Stokes system}

System \eqref{h1}--\eqref{h3} reduces to independent scalar parabolic equations for each component. We solve these equations one by one. Substitute the expression for $w^{(1)}$ from \eqref{h4} into \eqref{h1}:
\begin{equation*}
\frac{2\ell(\ell+1)}{r^2}\,w^{(1)}_{\ell m}=\frac{2}{r^3}\,\frac{\partial}{\partial r}\big(r^2w^r_{\ell m}\big)
=\frac{2}{r}\,\frac{\partial w^r_{\ell m}}{\partial r}+\frac{4}{r^2}\,w^r_{\ell m} .
\end{equation*}
Then \eqref{h1} takes the form
\begin{equation*}
\frac{\partial w^r_{\ell m}}{\partial t}=\frac{\partial^2w^r_{\ell m}}{\partial r^2}+\frac{4}{r}\,\frac{\partial w^r_{\ell m}}{\partial r}
-\frac{(\ell-1)(\ell+2)}{r^2}\,w^r_{\ell m},
\end{equation*}
or
\begin{equation}\label{h11}
\frac{\partial w^r_{\ell m}}{\partial t}=\frac{1}{r^4}\frac{\partial}{\partial r}\Big(r^4\frac{\partial w^r_{\ell m}}{\partial r}\Big)
-\frac{(\ell-1)(\ell+2)}{r^2}\,w^r_{\ell m}
=\frac{1}{r}\,\Delta_\ell\big(r\,w^r_{\ell m}\big).
\end{equation}

Equation \eqref{h11} is supplemented by the conditions
\begin{equation} \label{wr_cond}
w^r_{\ell m}(t,r_0)=0,\qquad w^r_{\ell m}(t,r)\to0,\ r\to\infty,\qquad w^r_{\ell m}(0,r)=w^r_{0,\ell m}(r).
\end{equation}

This boundary value problem is solved by the Weber transform.
The direct and inverse Weber transforms for the spherical Bessel functions $j_\ell$, $y_\ell$ are defined as
\begin{align*}
W_{\ell+\frac12,\ell+\frac12}[f](\lambda) =\sqrt \frac {2\lambda} \pi \int_{r_0}^\infty \frac{j_{\ell}(\lambda s)y_{\ell}(\lambda r_0) - y_{\ell}(\lambda s)j_{\ell}(\lambda r_0)}{\sqrt{j_{\ell}^2(\lambda r_0) + y_{\ell}^2(\lambda r_0)}} f(s) s^\frac 32 ds,
\\ 
W^{-1}_{\ell+\frac12,\ell+\frac12}[\hat f](r) = \sqrt \frac {2 r} \pi \int_{0}^\infty \frac{j_{\ell}(\lambda r)y_{\ell}(\lambda r_0) - y_{\ell}(\lambda r)j_{\ell}(\lambda r_0)}{\sqrt{j_{\ell}^2(\lambda r_0) + y_{\ell}^2(\lambda r_0)}} \hat f (\lambda) \lambda^\frac 32 d\lambda.
\end{align*}

Since $j_\ell$, $y_\ell$ satisfy
$$
\Delta_\ell j_\ell (\lambda r) = - \lambda^2 j_\ell(\lambda r),\qquad \Delta_\ell y_\ell (\lambda r) = - \lambda^2 y_\ell(\lambda r),
$$
the solution of problem \eqref{h11},\eqref{wr_cond} is given by
\begin{equation}\label{wr_sol}
w^r_{\ell m}(t,r) = \frac 1 {r^\frac 32} W^{-1}_{\ell+\frac12,\ell+\frac12} \left [ e^{-\lambda^2 t} W_{\ell+\frac12,\ell+\frac12} [s^\frac 32 w^r_{0,\ell m}(s)] \right ](r).
\end{equation}
The divergence-free relation \eqref{h4} immediately gives the solution for $w^{(1)}$:
\begin{equation}\label{w1_sol}
w^{(1)}_{\ell m}(t,r) =\frac{r}{\ell(\ell+1)} \left ( \frac{\partial w^r_{\ell m}(t,r)}{\partial r}+\frac{2}{r}\,w^r_{\ell m}(t,r) \right ).
\end{equation}

It remains to solve the last boundary value problem, for equation \eqref{h3} with the initial and boundary conditions \eqref{h8}, \eqref{h9}, \eqref{h7}. With the Robin condition \eqref{h7}, the operator $\Delta_\ell$ has a nontrivial kernel, which generates a degenerate Weber transform with respect to its generalized eigenfunctions. Consequently, the boundary value problem also has a stationary solution, which is precisely the curl of the stationary solution of the Stokes system. We find the solution using the degenerate Weber transform studied in~\cite{G3}; for our problem it has the form
\begin{align}\label{int:weberorrmod}
W_{\ell+\frac12,\ell-\frac12}[f](\lambda) =\sqrt \frac {2\lambda} \pi \int_{r_0}^\infty \frac{j_{\ell}(\lambda s)y_{\ell-1}(\lambda r_0) - y_{\ell}(\lambda s)j_{\ell-1}(\lambda r_0)}{\sqrt{j_{\ell-1}^2(\lambda r_0) + y_{\ell-1}^2(\lambda r_0)}} f(s) s^\frac 32 ds,
\\ \nonumber 
W^{-1}_{\ell+\frac12,\ell-\frac12}[\hat f](r) = \sqrt \frac {2 r} \pi \int_{0}^\infty \frac{j_{\ell}(\lambda r)y_{\ell-1}(\lambda r_0) - y_{\ell}(\lambda r)j_{\ell-1}(\lambda r_0)}{\sqrt{j_{\ell-1}^2(\lambda r_0) + y_{\ell-1}^2(\lambda r_0)}} \hat f (\lambda) \lambda^\frac 32 d\lambda.
\end{align}

The transform \eqref{int:weberorrmod} vanishes on the function
$r^{-\ell-\frac12}$, and for $f(r) \sqrt r \in L_2(r_0, \infty)$ the inversion formula takes the form (see~\cite{G3}):
\begin{equation*}
f(r)=W^{-1}_{\ell+\frac12,\ell-\frac12}\big[W_{\ell+\frac12,\ell-\frac12}[f]\big](r)
+(2\ell-1)\,r_0^{2\ell-1}\,r^{-\ell-\frac12}\int_{r_0}^\infty s^{\frac12-\ell}f(s)\,ds .
\end{equation*}

The solution of the exterior Robin problem \eqref{h3}, \eqref{h8}, \eqref{h9}, \eqref{h7} is given by
\begin{align*}
w^{(2)}_{\ell m}(t,r)={}&\frac{1}{r^{1/2}}\,W^{-1}_{\ell+\frac12,\ell-\frac12}
\Big[e^{-\lambda^2t}\,W_{\ell+\frac12,\ell-\frac12}\big[s^{1/2}w^{(2)}_{0,\ell m}(s)\big]\Big](r)
\\
&+\frac{(2\ell-1)\,r_0^{2\ell-1}}{r^{\ell+1}}\int_{r_0}^\infty s^{1-\ell}\,w^{(2)}_{0,\ell m}(s)\,ds .
\end{align*}

By \eqref{ortcond1}, the last integral equals $\tfrac{2\ell+1}{\ell(\ell+1)}v^r_{\infty,\ell m}$. It is nonzero only for $\ell=1$. This term is exactly the stationary solution of the Stokes system in vorticity form.

Finally,
\begin{align}
w^{(2)}_{\ell m}(t,r)={}&\frac{1}{r^{1/2}}\,W^{-1}_{\ell+\frac12,\ell-\frac12}
\Big[e^{-\lambda^2t}\,W_{\ell+\frac12,\ell-\frac12}\big[s^{1/2}w^{(2)}_{0,\ell m}(s)\big]\Big](r)
\nonumber
\\
&+\frac{3r_0^{2\ell-1}}{2r^{\ell+1}}\,v^r_{\infty,\ell m}.\label{w2_sol}
\end{align}
Here we have used that $v^r_{\infty,\ell m}=0$ for $\ell\ne1$; for $\ell=1$ the last term equals $\frac{3r_0}{2r^2}\,v^r_{\infty,1m}$ and coincides with the coefficient $w^{(2)}_{1m}$ of the curl of the stationary solution.

The Stokes system generates a continuous semigroup in $L_2(B_{r_0})$. The spectral structure of the heat equations \eqref{h1}--\eqref{h3} contains a single zero eigenvalue, corresponding to the stationary Stokes flow, and continuous spectrum along $\R_-$. Therefore system \eqref{w1} is dissipative, and the obtained solution generates a strongly continuous semigroup in $L_2(B_{r_0})$. As a result, we have proved the following theorem.
\begin{theorem} Let the vector field $\bv_0(\bx)$ satisfy \eqref{initboundsol}, and let $\curl \bv_0(\bx) \in L_2(B_{r_0})$. Then the curl of the solution of \eqref{st1}--\eqref{st5} is given by \eqref{vorticity_repres}, where the coefficients of the spherical harmonics are given by \eqref{wr_sol}, \eqref{w1_sol}, \eqref{w2_sol}.
\end{theorem}

\end{document}